\documentclass[12pt,reqno]{amsart}
\usepackage[margin=1in]{geometry}
\usepackage{amsmath,amssymb,mathtools,microtype}
\usepackage[hidelinks]{hyperref}
\numberwithin{equation}{section}
\newcommand{\F}{\mathbb F}
\newcommand{\GL}{\operatorname{GL}}
\newcommand{\SL}{\operatorname{SL}}
\newcommand{\Out}{\operatorname{Out}}
\newcommand{\Aut}{\operatorname{Aut}}
\newcommand{\Inn}{\operatorname{Inn}}
\newcommand{\PSL}{\operatorname{PSL}}
\newcommand{\End}{\operatorname{End}}
\newtheorem{theorem}{Theorem}[section]
\newtheorem{lemma}[theorem]{Lemma}
\newtheorem{proposition}[theorem]{Proposition}
\newtheorem{corollary}[theorem]{Corollary}
\title[The subgroup generated by derangements]
{A sharp index bound for the subgroup generated by derangements}

\author[X. Gao]{Xiaofang Gao}
\address{Xiaofang Gao. School of Mathematics and Statistics, Hubei University, Wuhan 430062, P.R. China.}
\email{gaoxiaofang2020@hotmail.com}

\author[Y. Yang]{Yong Yang}
\address{Yong Yang. Department of Mathematics, Texas State University, 601 University Drive,
San Marcos, TX 78666, USA}
\email{yang@txstate.edu}

\date{}
\hypersetup{pdftitle={A sharp index bound for the subgroup generated by derangements},pdfauthor={Yong Yang}}
\begin{document}
\raggedbottom
\begin{abstract}
Let $G$ be a finite transitive permutation group of degree $n\geq4$,
and let $D(G)$ be the subgroup generated by its derangements.
We prove that $|G:D(G)|\leq\sqrt n-1$ unless $G$ is a primitive
Frobenius group. Equivalently, if $G\leq\GL_d(q)$ is irreducible
and is not semiregular on the nonzero vectors, then the subgroup
generated by its elements with eigenvalue $1$ has index at most
$q^{d/2}-1$.
\end{abstract}
\maketitle

\section{Introduction}

All groups in this paper are finite. A derangement in a permutation
group is an element fixing no point. Jordan proved in 1872 that every
transitive permutation group of degree greater than one contains a
derangement; see, for example, \cite{BCGR}. For a transitive permutation
group $G$, let $D(G)$ denote the subgroup generated by its derangements.
This subgroup was first studied by Zantema \cite{Zantema}.
Cameron and Cohen \cite{CC} later proved that a transitive group $G$
of degree $n>1$ has at least $|G|/n$ derangements.

A Frobenius group is a transitive permutation group with nontrivial
point stabilizers in which every nonidentity element fixes at most
one point. Bailey, Cameron, Giudici and Royle
\cite[Conjecture~1.1]{BCGR} conjectured that a primitive non-Frobenius
group $G$ of degree $n\geq4$ satisfies
\[
 |G:D(G)|\leq\sqrt n-1,
\]
with equality only for groups of affine type. They proved the bound
for imprimitive groups and for primitive groups of nonaffine type
in \cite[Theorems~1.4 and~1.5]{BCGR}.
In 2025, Garzoni \cite[Theorem~1.6(3) and Corollary~1.2]{Garzoni}
established the linear and permutation index bounds for sufficiently
large vector spaces and permutation degrees, respectively.
The remaining cases were therefore primitive affine groups of bounded
degree. We remove this restriction for the index bound.

The affine case leads to the following linear statement,
conjectured in \cite[Conjecture~3.1]{BCGR}.
For a vector space $V=\F_q^d$, write $V^\#=V\setminus\{0\}$.
The group of invertible semilinear transformations of $V$ is denoted by
$\Gamma L(V)$ or $\Gamma L_d(q)$. The image of an element under
the natural map $\Gamma L(V)\to\Aut(\F_q)$ is its field part.
For $g\in\Gamma L(V)$, let
$C_V(g)=\{v\in V:g(v)=v\}$, and for a subgroup $K\leq\Gamma L(V)$ let
$C_V(K)=\bigcap_{g\in K}C_V(g)$.
If $G\leq\Gamma L(V)$, define
\[
 A(G)=\langle g\in G:C_V(g)\neq0\rangle.
\]
The notation $A(G)$ always refers to the indicated action on $V$.
A group is semiregular on a set if every point stabilizer is trivial.

\begin{theorem}\label{thm:linear}
Let $V=\F_q^d$ and let $G\leq\GL(V)$ be irreducible.
If $G$ is not semiregular on $V^\#$, then
\begin{equation}\label{eq:target}
 |G:A(G)|\leq q^{d/2}-1.
\end{equation}
\end{theorem}

For the affine permutation group $V\rtimes G$, one has
\begin{equation}\label{eq:affine}
 D(V\rtimes G)=V\rtimes A(G).
\end{equation}
Indeed, every nonidentity translation is a derangement. An affine map
$v\mapsto g(v)+u$ has a fixed point exactly when $u\in(1-g)V$.
Consequently, a coset $Vg$ contains a derangement exactly when
$C_V(g)\neq0$. This proves \eqref{eq:affine}; it is also
\cite[Proposition~3.1]{BCGR}.

Together with the reductions in \cite{BCGR}, this gives the
following permutation-theoretic result.

\begin{theorem}\label{thm:derangements}
Let $G$ be a finite transitive permutation group of degree $n\geq4$.
If $G$ is not a primitive Frobenius group, then
\[
 |G:D(G)|\leq\sqrt n-1.
\]
\end{theorem}

Conversely, under the hypotheses of Theorem~\ref{thm:linear},
nonsemiregularity forces $d\geq2$. The affine group $V\rtimes G$
has degree $q^d\geq4$ and is not Frobenius, since some nonidentity
element fixes both $0$ and a nonzero vector. Thus
Theorem~\ref{thm:derangements} and \eqref{eq:affine} imply
Theorem~\ref{thm:linear}. This implication does not require
irreducibility over the prime field.

The restriction $n\geq4$ is necessary with our convention: the
regular groups of degrees $2$ and $3$ have $D(G)=G$, whereas
$\sqrt n-1<1$. The examples in \cite[Section~3.2]{BCGR} show that
the bound is sharp.

We first make the standard linear reductions and pass to a linearly
primitive group. The proof then has two main ingredients. In defining
characteristic, two conjugate Sylow subgroups give a fixed space of
at most half the dimension. For symplectic-type normal subgroups, we
count vectors whose stabilizers have maximal order. These two arguments
dispose of most normal factors. The remaining factors are handled by
cross-characteristic degree bounds and the degree-two cases
$Q_8$ and $\SL_2(5)$.

\section{Linear reductions}

Throughout the linear arguments, $V$ is a nonzero vector space over a
finite field and $G\leq\Gamma L(V)$. Unless another set is specified,
semiregularity means that no nonidentity element fixes a vector in
$V^\#$; the representation is then also called fixed-point-free.
For $N\leq G$ and an $N$-invariant set $\Omega$, write
$N\backslash\Omega$ for the set of $N$-orbits on $\Omega$.
The subgroup $A(G)$ is normal in $G$, since fixing a nonzero vector
is invariant under conjugation.

\begin{lemma}\label{lem:orbit}
Let $N\triangleleft G$ with $N\leq A(G)$, and let $\Omega$ be a
nonempty $G$-invariant subset of $V^\#$. Then
\[
 |G:A(G)|\mid |N\backslash\Omega|.
\]
In particular, $|G:A(G)|$ divides $|V|-1$.
If $G$ is nonsemiregular and acts faithfully on $\Omega$, then
$|G:A(G)|$ is a proper divisor of $|\Omega|$, and hence is at most
$|\Omega|/2$.
\end{lemma}
\begin{proof}
If $g$ stabilizes the $N$-orbit of $v\in\Omega$, then $g(v)=n(v)$
for some $n\in N$. Thus $n^{-1}g$ fixes $v$, and $g\in A(G)$.
Every point stabilizer in the action on $N\backslash\Omega$ is
therefore contained in $A(G)$. Each orbit length is divisible by
$|G:A(G)|$, and their sum gives the first assertion. Taking $N=1$
and $\Omega=V^\#$ gives the second.

For the final assertion, write $A=A(G)$. Since $A\neq1$ and the
action on $\Omega$ is faithful, $|A\backslash\Omega|<|\Omega|$.
Applying the first assertion with $N=1$ and $N=A$ shows that
$|G:A|$ divides $|\Omega|$ and is smaller than $|\Omega|$.
\end{proof}

\begin{lemma}\label{lem:p}
If $p$ is the characteristic of $V$, every $p$-element of $G$ lies
in $A(G)$. In particular, $p\nmid |G:A(G)|$.
\end{lemma}
\begin{proof}
A $p$-element is unipotent on the underlying $\F_p$-space, so has a
nonzero fixed vector. The last assertion also follows from
Lemma~\ref{lem:orbit}.
\end{proof}

The reducible bound is \cite[Proposition~3.2]{BCGR}.
The same orbit argument gives the following stronger divisibility statement.

\begin{proposition}
If $G\leq\GL_d(q)$ has an invariant subspace of dimension $r$, where
$0<r<d$, then
\[
 |G:A(G)|\mid q^{\gcd(d,r)}-1.
\]
Consequently \eqref{eq:target} holds for reducible groups.
\end{proposition}
\begin{proof}
Apply Lemma~\ref{lem:orbit} with $N=1$ to the nonzero vectors in
the invariant subspace and in $V$. The index divides both
$q^r-1$ and $q^d-1$, whose greatest common divisor is
$q^{\gcd(d,r)}-1$. Since $\gcd(d,r)\leq d/2$, the bound follows.
\end{proof}

An irreducible linear group is linearly imprimitive if it permutes
the summands of a direct-sum decomposition of $V$ into at least two
nonzero subspaces. Such a decomposition is a system of imprimitivity.
Otherwise the group is linearly primitive.

\begin{proposition}\label{prop:imprimitive}
Let $V$ be an $\F_Q$-space and suppose that $G\leq\Gamma L(V)$
permutes the summands of a decomposition
\[
 V=V_1\oplus\cdots\oplus V_t,
 \qquad t\geq2,\qquad \dim_{\F_Q}V_i=m.
\]
If $G$ is nonsemiregular on $V^\#$, then
\[
 |G:A(G)|\leq Q^{mt/2}-1.
\]
\end{proposition}
\begin{proof}
The set $\Omega=\bigcup_{i=1}^t V_i^\#$ is $G$-invariant and has
size $t(Q^m-1)$. Its action is faithful: a semilinear transformation
fixing every vector in each summand fixes their direct sum.
Lemma~\ref{lem:orbit} and Bernoulli's inequality give
\[
 |G:A(G)|\leq\frac t2(Q^m-1)
 \leq Q^{mt/2}-1.\qedhere
\]
\end{proof}

\begin{lemma}\label{lem:semiregular-linear-kernel}
Let $m\geq1$ and let $G\leq\Gamma L_m(Q)$. Suppose that
$H=G\cap\GL_m(Q)$ is semiregular on $\F_Q^m\setminus\{0\}$, whereas
$G$ is not semiregular. Then
\[
 |G:A(G)|\leq Q^{m/2}-1.
\]
For $m=1$, the hypothesis on $H$ is automatic.
\end{lemma}
\begin{proof}
Let $A=A(G)$, let $f=|G:H|$, and let $b$ be the order of the fixed
field of the image of $G$ in $\Aut(\F_Q)$, so that $Q=b^f$.
The field image is generated by $\tau:v\mapsto v^b$.
Let $\Delta$ be the set of nonidentity elements of $G$ fixing a
nonzero vector. No element of $\Delta$ belongs to $H$.
If $x\in\Delta$ has field part of order $r$, then $x^r\in H$ fixes a
nonzero vector. Hence $x^r=1$. Hilbert's Theorem~90 for $\GL_m$
shows that $x$ is conjugate in $\GL_m(Q)$ to its field part.
In particular, if its field part is $\tau^\ell$, where $\ell\mid f$,
then $C_V(x)$ has order $b^{m\ell}$.

Suppose first that some $x\in\Delta$ has field part $\tau^\ell$,
where $\ell\mid f$ and $\ell<f/2$. The elements $x^{-1}x^h$, with
$h\in H$, belong to $A\cap H$ and take $|H:C_H(x)|$ distinct values.
Consequently
\[
 |H:A\cap H|\leq |C_H(x)|\leq b^{m\ell}-1,
\]
where the second inequality follows because $C_H(x)$ acts
semiregularly on $C_V(x)\setminus\{0\}$. The image of $A$ in $G/H$
contains the image of $x$, of order $f/\ell$, and hence
\[
 |G:A|\leq\ell(b^{m\ell}-1)\leq b^{fm/2}-1.
\]
For the last inequality, $f\geq3\ell$ and $b^m\geq2$.
The cases $\ell=1,2,3$ follow directly; for $\ell\geq4$, use
$\ell\leq2^{\ell/2}\leq b^{m\ell/2}$.

It remains to consider the case in which no element of $\Delta$ has
field part $\tau^\ell$ with $\ell<f/2$. If $x\in\Delta$ has field
part $\tau^j$, then a suitable power of $x$ still fixes a nonzero
vector and has field part $\tau^{\gcd(j,f)}$. Hence $f$ is even and
the field part of every element of $\Delta$ is $\tau^{f/2}$.
Each element of $\Delta$ is therefore an involution and fixes exactly
$Q^{m/2}-1$ nonzero vectors.
The fixed sets of distinct elements of $\Delta$ are disjoint:
their quotient belongs to $H$, which is semiregular.
Their union $\Omega$ is $G$-invariant, and every point of $\Omega$
has stabilizer of order $2$ in $A$.
The image of $A$ in $G/H$ has order $2$, so $|A|=2|A\cap H|$.
The number of $A$-orbits on $\Omega$ is therefore
\[
 \frac{|\Delta|}{|A\cap H|}\bigl(Q^{m/2}-1\bigr)
 \leq Q^{m/2}-1,
\]
since $\Delta$ is contained in one coset of $A\cap H$ in $A$.
Lemma~\ref{lem:orbit}, with $N=A$, gives the required bound.
When $m=1$, the group $H$ consists of scalars, so the hypothesis that
$H$ is semiregular on $\F_Q^\times$ is automatic.
\end{proof}
\section{Centralizers and quotient groups}

For a group $K$, write $\Aut(K)$ and $\Inn(K)$ for its automorphism
and inner automorphism groups, and $\Out(K)=\Aut(K)/\Inn(K)$ for
its outer automorphism group.

\begin{lemma}\label{lem:centralizer}
Let $C\leq G\leq\Gamma L_s(Q)$ and suppose that
\[
 C\cap\GL_s(Q)\leq\F_Q^\times I.
\]
If $Z_0\leq C\cap A(G)\cap\F_Q^\times I$ has order $z$, then
\[
 |C:C\cap A(G)|\mid\frac{Q-1}{z}.
\]
In particular, $|C:C\cap A(G)|$ divides $Q-1$.
\end{lemma}
\begin{proof}
Let the image of $C$ in $\Aut(\F_Q)$ be generated by $\sigma$,
of order $r$, and let $x=B\sigma\in C$ map to $\sigma$.
Since $x^r\in C\cap\GL_s(Q)$, there is
$\mu\in(\F_Q^\times)^{\langle\sigma\rangle}$ with $x^r=\mu I$.
The norm map onto the fixed field of $\sigma$ is surjective, so there
is $\lambda\in\F_Q^\times$ with norm $\mu^{-1}$. Then
$(\lambda x)^r=1$, and Hilbert's Theorem~90 for $\GL_s$ gives
$T\in\GL_s(Q)$ such that
\[
 T^{-1}(\lambda x)T=\sigma.
\]
After conjugating by $T$, we may therefore assume that
$C\leq\F_Q^\times\rtimes\langle\sigma\rangle$ acts coordinatewise
on $\F_Q^s$. This conjugation fixes $Z_0$.

Let $U\cong\F_Q$ be a coordinate line. The group $C$ normalizes
$Z_0$, so it acts on the set $\Omega$ of $Z_0$-orbits on $U^\#$,
of size $(Q-1)/z$. If $c\in C$ stabilizes the orbit of $v\in U^\#$,
then $c(v)=\zeta v$ for some $\zeta\in Z_0$.
Thus $\zeta^{-1}c$ fixes $v$, and $c\in A(G)$.
Every stabilizer is therefore contained in $C\cap A(G)$.
Hence $|C:C\cap A(G)|$ divides each $C$-orbit length
on $\Omega$, and hence divides $(Q-1)/z$.
\end{proof}

\begin{lemma}\label{lem:mixed-full-images}
Let $R=R_1\cdots R_u\triangleleft G\leq\Gamma L_s(Q)$, where the
$R_i$ are pairwise commuting normal subgroups of $G$. Set $C=C_G(R)$
and suppose that $C\cap\GL_s(Q)$ consists of scalar matrices.
For each $i$, let $B_i$ be the image of $G$ in $\Out(R_i)$ if
$R_i\leq A(G)$, and in $\Aut(R_i)$ otherwise.
If $Z_0\leq C\cap A(G)\cap\F_Q^\times I$ has order $z$, then
\[
 |G:A(G)|\mid\frac{Q-1}{z}\prod_i|B_i|.
\]
If $Q$ has characteristic $p$, the $p$-part of the right-hand side
may be removed.
\end{lemma}
\begin{proof}
Write $A=A(G)$ and let $K$ be the product of those $R_i$ contained
in $A$. The conjugation map into $\prod_i B_i$ has kernel $KC$.
Indeed, an element in the kernel centralizes every factor outside
$K$ and induces an inner automorphism on each factor of $K$.
For each factor contained in $K$, take an element inducing the same
inner automorphism. Because distinct factors commute, the product of
these elements has the same action on $R$. Conversely, every element
of $KC$ lies in the kernel.

Thus $G/KC$ embeds in $\prod_i B_i$. Since $K\leq A$, the index
$|G:CA|$ divides $\prod_i|B_i|$. Lemma~\ref{lem:centralizer} gives
$|C:C\cap A|\mid(Q-1)/z$, and
\[
 |G:A|=|G:CA|\,|C:C\cap A|.
\]
This gives the asserted divisibility. The final assertion follows
from Lemma~\ref{lem:p}.
\end{proof}
\section{Degree two and multiplicities}\label{sec:degree-two}

We write $C_n$ for the cyclic group of order $n$, $S_n$ and $A_n$
for the symmetric and alternating groups of degree $n$, and $Q_8$
for the quaternion group of order $8$.

\begin{lemma}\label{lem:sl25-isolated-exact}
Suppose that $S\cong\SL_2(5)$ is an absolutely irreducible subgroup
of $\GL_2(Q)$ and $S\triangleleft G\leq\Gamma L_2(Q)$.
If $G$ is nonsemiregular, then
\[
 |G:A(G)|\leq Q-1.
\]
\end{lemma}
\begin{proof}
Let $A=A(G)$, $H=G\cap\GL_2(Q)$ and $C=C_G(S)$.
If $H$ is semiregular, apply
Lemma~\ref{lem:semiregular-linear-kernel}.
Suppose that $H$ is not semiregular. We claim that $S\leq A$.
Otherwise $A\cap S\leq Z(S)$, and $[S,A]\leq A\cap S\leq Z(S)$.
Since $S$ is perfect, this forces $[S,A]=1$.
Thus $A\leq C$, and Schur's lemma gives
$A\cap H\leq\F_Q^\times I$, contrary to the existence of a
nonidentity element of $H$ fixing a nonzero vector.

The centre of $S$ has order $2$ and is contained in $C\cap A$.
Moreover, $C\cap\GL_2(Q)\leq\F_Q^\times I$ and
$|G:SC|\leq|\Out(S)|=2$. Lemma~\ref{lem:centralizer} gives
\[
 |G:A|=|G:AC|\,|C:C\cap A|
 \leq2\frac{Q-1}{2}=Q-1.\qedhere
\]
\end{proof}

\begin{lemma}\label{lem:q8-isolated-exact}
Suppose that $P\cong Q_8$ is an absolutely irreducible subgroup
of $\GL_2(Q)$, where $Q$ is odd, and
$P\triangleleft G\leq\Gamma L_2(Q)$.
If $G$ is nonsemiregular, then
\[
 |G:A(G)|\leq Q-1.
\]
\end{lemma}
\begin{proof}
Let $A=A(G)$, $H=G\cap\GL_2(Q)$, $C=C_G(P)$ and
$Z=\F_Q^\times I$.
The group $G$ permutes the three cyclic subgroups of order $4$
in $P$; let $B\leq S_3$ be its permutation image.

Suppose first that $3\nmid|B|$. Then $G$ normalizes a cyclic
subgroup $K$ of order $4$ in $P$.
If $Q\equiv1\pmod4$, the two eigenlines of $K$ form a decomposition
permuted by $G$, so Proposition~\ref{prop:imprimitive} applies.
If $Q\equiv3\pmod4$, the algebra $\F_Q[K]$ is a field of order
$Q^2$. Since $G$ normalizes this field, it embeds in
$\Gamma L_1(Q^2)$. The case $m=1$ of
Lemma~\ref{lem:semiregular-linear-kernel} gives the required bound.

We may therefore assume $3\mid|B|$. If $H$ is semiregular, apply
Lemma~\ref{lem:semiregular-linear-kernel}.
Suppose that $H$ is nonsemiregular. We first show that $P\leq A$.
Let $N=A\cap H$ and let $J$ be the image of $G$ in
$\Aut(P)\cong S_4$. Since $J$ contains $\Inn(P)\cong C_2^2$
and has quotient $B$, it is $A_4$ or $S_4$.
The image of $N$ is a nontrivial normal subgroup of $J$:
otherwise $N$ would consist of scalars, whereas it contains a
nonidentity element fixing a nonzero vector.
Thus this image contains $\Inn(P)$, and $N\cap PZ$ maps onto
$P/Z(P)\cong C_2^2$.
If $N\cap P\leq Z(P)$, this image would be a quotient of
$(N\cap PZ)/(N\cap P)$, which is cyclic as a subgroup of $PZ/P$.
This is impossible. Hence $N\cap P$ contains a noncentral element.
Its normality in $G$, together with the transitivity of $B$ on
the three cyclic subgroups, gives $P\leq N\leq A$.

Suppose that $Q\equiv1\pmod4$. The eigenlines of the three cyclic
subgroups of order $4$ in $P$ give six distinct lines: a common
eigenline for two of these subgroups would be $P$-invariant.
Let $\Omega$ be the union of their nonzero vectors. This set is
$G$-invariant, and $P$ acts semiregularly on it. Therefore
\[
 |P\backslash\Omega|=\frac{6(Q-1)}8=\frac{3(Q-1)}4.
\]
Lemma~\ref{lem:orbit} gives
$|G:A|\mid3(Q-1)/4$, proving the bound in this case.

Finally, suppose that $Q\equiv3\pmod4$.
Choose a nonidentity element $x\in H$ fixing a nonzero vector.
Its image in $B$ is nontrivial. Indeed, otherwise $x=uz$ for
some $u\in P$ and $z\in Z$.
If $u\in Z(P)$, then $x$ is a scalar, contrary to its choice.
If $u\notin Z(P)$, its minimal polynomial is $X^2+1$, and
no scalar multiple of $u$ has eigenvalue $1$ when $-1$ is not
a square in $\F_Q$.
The image of $A$ in $B$ is therefore a nontrivial normal subgroup
and contains the subgroup of order $3$.
Together with $P\leq A$, this gives $|G:AC|\leq2$.
Since $Z(P)\leq C\cap A$ has order $2$ and
$C\cap\GL_2(Q)\leq Z$, Lemma~\ref{lem:centralizer} yields
\[
 |G:A|\leq2\frac{Q-1}{2}=Q-1.\qedhere
\]
\end{proof}

For the remaining statements in this section, suppose that
$G\leq\GL_d(q)$ is irreducible and linearly primitive.
Choose an extension field $\F_Q$, with $Q=q^e$, of maximal size
such that
\[
 G\leq\Gamma L_s(Q),\qquad d=es,
\]
and let $H=G\cap\GL_s(Q)$. These assumptions remain in force for
the rest of this section. If $N$ acts linearly on $V$, let $V_N$
denote the restricted module. A module is homogeneous if it is a
direct sum of isomorphic irreducible modules; the number of
summands is its multiplicity.

For a prime $r$, let $O_r(H)$ be the largest normal $r$-subgroup
of $H$. The Fitting subgroup $F(H)$ is the product of these
subgroups. A group is quasisimple if it is perfect and its
quotient by its centre is nonabelian simple. A component of $H$
is a subnormal quasisimple subgroup. The product $E(H)$ of all
components is the layer, and $F^*(H)=F(H)E(H)$ is the
generalized Fitting subgroup.

\begin{lemma}\label{lem:characteristic-homogeneity}
Every characteristic subgroup $N$ of $H$ acts homogeneously on
$V$ over $\F_Q$, and its irreducible constituents are absolutely
irreducible.
\end{lemma}
\begin{proof}
The subgroup $N$ is normal in $G$. Clifford's theorem and the
linear primitivity of $G$ show that $V_N$ is homogeneous over
$\F_q$. Consequently
$\mathcal E=\End_{\F_qN}(V)\cong M_t(K)$, where $K$ is a finite
field. The scalar field $\F_Q$ is contained in $\mathcal E$.
The group $G$ normalizes both $\F_Q$ and the centre $K$ of
$\mathcal E$, and hence normalizes the commutative algebra
$K\F_Q$ they generate. This algebra is a product of finite fields.
Its primitive idempotents would give a system of imprimitivity
unless it were a field. The maximality of $Q$ therefore gives
$K\leq\F_Q$. Hence
\[
 \End_{\F_QN}(V)
 =C_{\mathcal E}(\F_Q)\cong M_u(\F_Q)
\]
for some $u$.
The restriction to $\F_QN$ is semisimple. Indeed, an
$\F_qN$-equivariant projection onto an $\F_QN$-submodule may be
averaged over $\F_Q^\times$ to obtain an $\F_Q$-linear projection.
The displayed endomorphism algebra therefore shows that $V_N$ is
homogeneous with absolutely irreducible constituents.
\end{proof}

\begin{lemma}\label{lem:linear-kernel-absolute}
The group $H$ acts absolutely irreducibly on $V$ over $\F_Q$.
\end{lemma}
\begin{proof}
By Lemma~\ref{lem:characteristic-homogeneity}, the $\F_QH$-module
$V$ is a direct sum of $t$ copies of an absolutely irreducible
module. Thus $\mathcal E=\End_{\F_QH}(V)\cong M_t(\F_Q)$.
Let $g\in G$ map to a generator of $G/H$, let $\sigma$ be its
field part, and write $f=|G:H|$.
Conjugation by $g$ induces a $\sigma$-semilinear algebra
automorphism $\alpha$ of $\mathcal E$.
Since $g^f\in H$ centralizes $\mathcal E$, we have $\alpha^f=1$.
Every such automorphism has the form
\[
 \alpha(X)=B X^\sigma B^{-1}
\]
for some $B\in\GL_t(Q)$.
The equality $\alpha^f=1$ gives
\[
 B B^\sigma\cdots B^{\sigma^{f-1}}=\mu I,
 \qquad \mu\in(\F_Q^\times)^{\langle\sigma\rangle}.
\]
Multiplying $B$ by a scalar does not change $\alpha$.
The norm to the fixed field of $\sigma$ is surjective, so we may
assume $\mu=1$. Hilbert's Theorem~90 for $\GL_t$ shows that
$\alpha$ is conjugate to the entrywise action of $\sigma$.
Consequently
$\mathcal E^\alpha\cong M_t(\F_Q^{\langle\sigma\rangle})$.
If $t>1$, this fixed algebra contains a nontrivial idempotent.
Its image is a proper nonzero subspace of $V$ invariant under
both $H$ and $g$, contrary to the irreducibility of $G$.
Thus $t=1$.
\end{proof}

\begin{lemma}\label{lem:cyclic-multiplicity}
Let $N\triangleleft K$ be finite groups with $K/N$ cyclic.
If an absolutely irreducible $\F_QK$-module restricts homogeneously
to $N$, with absolutely irreducible constituents, then its
restriction to $N$ is absolutely irreducible.
\end{lemma}
\begin{proof}
Extend scalars to an algebraic closure and write the restricted
module as $U\otimes M$, where $N$ acts irreducibly on $U$ and
trivially on $M$. Let $xN$ generate $K/N$.
Homogeneity implies that the action of $x$ has the form
$T\otimes B$, where $T$ intertwines the action of $N$ with its
conjugate by $x$.
An eigenline of $B$ gives a nonzero $K$-invariant subspace
$U\otimes\langle v\rangle$. Irreducibility forces $\dim M=1$.
\end{proof}

\begin{proposition}\label{prop:isolated-multiplicity-one}
Suppose that $F^*(H)=Z(H)R$, where $R\cong Q_8$ or $\SL_2(5)$
and $C_H(R)=Z(H)\leq\F_Q^\times I$.
If an irreducible constituent of $V_R$ has dimension $2$, then
$\dim_{\F_Q}V=2$.
\end{proposition}
\begin{proof}
Let $F=F^*(H)$. The subgroup $R$ is characteristic in $F$.
For $R\cong\SL_2(5)$, this follows from $R=F'$.
For $R\cong Q_8$, we have $F'=\langle-I\rangle$, and $R$ is
generated by the noncentral elements of $F$ whose square is $-I$.
Indeed, write such an element as $rz$, with $r\in R$ and
$z\in Z(H)$. Then $r^2=-I$ and $z^2=1$. Since $z$ is scalar and
$Q$ is odd, we have $z=\pm I\in R$, and hence $rz\in R$.

Conjugation on $R$ gives $H/F\leq\Out(R)$, which is isomorphic
to $C_2$ or $S_3$. Set $K=H'F$. Every subgroup of $S_3$ has
cyclic derived subgroup and cyclic abelianization, so both
$H/K$ and $K/F$ are cyclic.
The subgroups $K$ and $F$ are characteristic in $H$.
Their restrictions are therefore homogeneous with absolutely
irreducible constituents by
Lemma~\ref{lem:characteristic-homogeneity}.
Since $H$ acts absolutely irreducibly by
Lemma~\ref{lem:linear-kernel-absolute}, two applications of
Lemma~\ref{lem:cyclic-multiplicity}, first to $K\triangleleft H$
and then to $F\triangleleft K$, show that $F$ acts absolutely
irreducibly. Scalar elements do not change invariant subspaces,
so $R$ also acts absolutely irreducibly.
Its irreducible constituent has degree $2$, and hence
$\dim_{\F_Q}V=2$.
\end{proof}
\section{Quasisimple factors}

We begin with a fixed-space lemma for normal products of components.
Its advantage is that neither the constituent degree nor its
multiplicity enters the argument.

\begin{lemma}\label{lem:two-sylow-fixedspaces}
Let $V=\F_Q^s$, where $Q$ has characteristic $p$, and let
$G\leq\Gamma L(V)$. Suppose that $R\triangleleft G$ is contained in
$\GL(V)$, that $C_V(R)=0$, and that
\[
 R=\langle P,P^x\rangle
 \qquad\text{for some }P\in\operatorname{Syl}_p(R)\text{ and }x\in R.
\]
If $c=\dim_{\F_Q}C_V(P)$, then
\[
 1\leq c\leq s/2,
 \qquad |G:A(G)|\leq Q^c-1\leq Q^{s/2}-1.
\]
\end{lemma}
\begin{proof}
A $p$-group in characteristic $p$ has a nonzero common fixed vector,
so $c\geq1$. The spaces $C_V(P)$ and $C_V(P^x)$ have the same
dimension and intersect in $C_V(R)=0$, giving $2c\leq s$.
By Lemma~\ref{lem:p}, both $P$ and $P^x$ lie in $A(G)$, and hence
$R\leq A(G)$.

Consider the set
\[
 \Omega=\bigcup_{r\in R}C_V(P^r)^\#.
\]
Since $R\triangleleft G$, the group $G$ permutes the Sylow
$p$-subgroups of $R$, so $\Omega$ is $G$-invariant.
Every $R$-orbit on $\Omega$ meets $C_V(P)^\#$.
Lemma~\ref{lem:orbit} therefore gives
\[
 |G:A(G)|\leq |R\backslash\Omega|
 \leq |C_V(P)^\#|=Q^c-1.\qedhere
\]
\end{proof}

\begin{corollary}\label{cor:quasisimple-sylow}
Let $V=\F_Q^s$ have characteristic $p$, and let
$G\leq\Gamma L(V)$. Suppose that $G$ permutes transitively a set
of commuting quasisimple subgroups $S_1,\ldots,S_u$ of $\GL(V)$,
and let $R=S_1\cdots S_u$. Assume that $C_V(R)=0$.
Then
\[
 |G:A(G)|\leq Q^{s/2}-1
\]
if any of the following holds:
\begin{enumerate}
\item $p=2$;
\item $S_1/Z(S_1)$ is isomorphic to a simple group of Lie type in
characteristic $p$;
\item $p=3$ and $S_1/Z(S_1)\cong A_5$.
\end{enumerate}
\end{corollary}
\begin{proof}
In each case the simple quotient is generated by two Sylow
$p$-subgroups. For (1), this is
\cite[Corollary~2, with $r=2$]{BG}.
For (2), the product decomposition in \cite[Theorem~1]{GLMS}
uses a Sylow $p$-subgroup and its opposite, which is conjugate to it.
The Tits group is excluded from this factorization theorem;
in characteristic $2$ it is already covered by (1).
For (3), use $A_5=\langle(123),(345)\rangle$.

The same generation statement holds for a quasisimple central
extension $S$ of the simple quotient. Let
$P\in\operatorname{Syl}_p(S)$ and take $x\in S$ so that the images of
$P$ and $P^x$ generate $S/Z(S)$. If $K=\langle P,P^x\rangle$, then
$S=KZ(S)$, so $K\triangleleft S$ and $S/K$ is abelian.
The perfectness of $S$ gives $K=S$.

For each $i$, let $P_i\in\operatorname{Syl}_p(S_i)$ and take
$x_i\in S_i$ with $S_i=\langle P_i,P_i^{x_i}\rangle$.
Since the $S_i$ commute, $P=P_1\cdots P_u$ is a Sylow
$p$-subgroup of $R$, and, for $x=x_1\cdots x_u$,
$R=\langle P,P^x\rangle$.
Lemma~\ref{lem:two-sylow-fixedspaces} now gives the result.
\end{proof}

In (2), simple groups of Lie type are taken in their usual simple
presentations, with exceptional isomorphisms understood. Small
derived groups are treated via their simple-group isomorphisms;
in particular, ${}^2G_2(3)'\cong\PSL_2(8)$ is treated as
$\PSL_2(8)$, whose defining characteristic is $2$.
When $G$ is irreducible on the original vector space, the hypothesis
$C_V(R)=0$ is automatic for a nontrivial normal subgroup $R$:
its fixed space is $G$-invariant, and faithfulness excludes
$C_V(R)=V$.

\begin{lemma}\label{lem:qsimple-absorb}
Let $S\leq G$ be quasisimple, and suppose that $V_S$ is homogeneous
with a faithful absolutely irreducible constituent of degree $m$.
Then $S\leq A(G)$ unless $S\cong\SL_2(5)$, $m=2$, and $S$ is
semiregular on the nonzero vectors of that constituent.
\end{lemma}
\begin{proof}
If a noncentral element of $S$ fixes a nonzero vector, its normal
closure is $S$, and $S\leq A(G)$. Nonidentity central elements act
as nonidentity scalars on a faithful absolutely irreducible
constituent. Thus, if $S\not\leq A(G)$, its action is fixed-point-free,
and the theorem in \cite{Mazurov} gives $S\cong\SL_2(5)$.
Its faithful irreducible character degrees are $2,2,4,6$.
On an element of order $3$, the corresponding character values are
$-1,-1,1,0$, so the fixed-space dimensions are $0,0,2,2$;
see \cite{Atlas}. A fixed-point-free action has characteristic
coprime to $120$, so these character calculations apply to the
present representation. Consequently $m=2$.
\end{proof}

For a prime power $Q$ and an integer $m\geq2$, define
\[
 \rho_Q(m)=\frac{Q^{m/2}-1}{Q-1}.
\]
In the notation of \cite{Atlas}, $c.T$ denotes a quasisimple
central extension of a simple group $T$ by a cyclic group of
order $c$; subscripts distinguish different such extensions.

\begin{proposition}\label{prop:full-quasisimple}
Let $S\leq\GL_m(Q)$ be a faithful absolutely irreducible
quasisimple group, where $Q$ is odd of characteristic $p$ and
$m\geq3$. Suppose that $S/Z(S)$ is not isomorphic to a simple group
of Lie type in characteristic $p$.
Let $b$ be the order of the image of $N_{\Gamma L_m(Q)}(S)$ in
$\Out(S)$ under conjugation. Then
\[
 b\leq\rho_Q(m).
\]
If $m=3$, the possibilities are
\[
 S\cong A_5,\quad\PSL_2(7),\quad3.A_6,\quad3.A_7.
\]
In the first two cases $Z(S)=1$ and $b\leq2$; in the last two
cases $|Z(S)|=3$, $b\leq4$, and $Q\geq19$.
\end{proposition}
\begin{proof}
Write $T=S/Z(S)$ and $Q=p^a$. The natural map
$\Out(S)\to\Out(T)$ is injective, since a central automorphism
of a perfect group is trivial.

Suppose first that $m\geq8$. Restriction of scalars embeds $S$
in $\GL_{am}(p)$, and perfectness gives $S\leq\SL_{am}(p)$.
Thus $T$ is a simple section of $\SL_{am}(p)$, and
\cite[Lemma~7.8]{GMP} yields
\[
 b\leq |\Out(T)|\leq4am.
\]
Since $Q\geq3^a$ and $3^{a-1}\geq a$, we have
\[
 \rho_Q(8)=1+Q+Q^2+Q^3\geq1+39a>32a.
\]
Moreover, for $m\geq8$,
\[
 \frac{\rho_Q(m+1)}{\rho_Q(m)}>\sqrt Q
 >\frac98\geq\frac{m+1}{m}.
\]
It follows by induction that $\rho_Q(m)>4am$ for all $m\geq8$.

It remains to consider $3\leq m\leq7$. The corrected list
\cite[Table~2]{HMcorr}, together with the generic families in
\cite[Table~2]{HM}, gives the following bounds:
\[
\begin{array}{c|c|c}
 m&\text{group or cases}&\text{upper bound for }b\\ \hline
 3&A_5,\ \PSL_2(7)&2\\
 3&3.A_6,\ 3.A_7&4\\
 4,5&\text{all cases}&4\\
 6,7&\text{all cases}&12.
\end{array}
\]
Here the representation lists identify the groups, and the outer
automorphism orders come from their entries in \cite{Atlas}.
Among the exceptional quotients in degrees $6$ and $7$, the largest
outer orders are $12$ for $\PSL_3(4)$ and $8$ for
$\operatorname{PSU}_4(3)$; every other exceptional quotient has
outer order at most $4$. In degrees $4$ and $5$, only the cyclic
fourfold cover $4_2.\PSL_3(4)$ needs more than the full outer-order
bound. We justify its bound below.

The generic alternating-group family has outer order at most $4$.
For the generic family $T=\PSL_2(t)$, with $t\neq4,9$, the degree
formulas in \cite[Table~2]{HM} give $t\leq2m+1\leq15$.
Thus $t\in\{5,7,8,11,13\}$, whose outer orders are respectively
$2,2,3,2,2$; see \cite{Atlas}.
The cross-characteristic degrees of $\PSL_2(8)$ are at least $7$,
so the bound is at most $2$ when $m\leq5$.
The cases $t=4,9$ are already included through $A_5$ and $A_6$.

For the fourfold cover, let $\widetilde T$ be the universal central
extension of $T=\PSL_3(4)$ and write $S=\widetilde T/K$.
Let $M\cong C_4\times C_4$ be the $2$-part of $Z(\widetilde T)$.
Since $Z(S)\cong C_4$, the image of $K\cap M$ in $M/2M$ is a
one-dimensional subspace. An automorphism $\alpha$ of $S$ induces
an automorphism of $T$, which lifts to an automorphism
$\widetilde\alpha$ of $\widetilde T$. If
$\pi:\widetilde T\to S$ is the quotient map, then
$\pi\widetilde\alpha$ and $\alpha\pi$ induce the same map on $T$.
Their difference is a homomorphism from the perfect group
$\widetilde T$ to $Z(S)$, so $\pi\widetilde\alpha=\alpha\pi$. Hence
$\widetilde\alpha$ preserves $K$ and the indicated subspace of
$M/2M$. An outer automorphism of $T$ of order $3$ acts on $M/2M$
without a nonzero fixed vector; see \cite[p.~23]{Atlas}.
It therefore permutes the three nonzero elements cyclically.
Over $\F_2$, a one-dimensional subspace has just one nonzero
vector, so no such subspace is invariant. Since $|\Out(T)|=12$, the outer image induced on a cyclic
fourfold cover has order at most $4$.

Finally, the degree-$3$ rows give the stated list. For $3.A_6$ and
$3.A_7$, the scalar centre of order $3$ forces $Q\equiv1\pmod3$.
The only odd prime powers less than $19$ with this congruence
are $7$ and $13$. In both cases $Q$ has multiplicative order $4$
modulo $5$, so none of $Q^i-1$ for $1\leq i\leq3$ is divisible
by $5$. Hence $5\nmid|\GL_3(Q)|$, whereas $5\mid|S|$.
Thus $Q\geq19$, and $4<\rho_{19}(3)\leq\rho_Q(3)$.
The other rows follow from monotonicity and
\[
 2<\rho_3(3),\qquad4=\rho_3(4),\qquad12<\rho_3(6)=13.\qedhere
\]
\end{proof}

\section{Symplectic-type factors}

For a prime $r$, an $r$-group is extraspecial if its centre, derived
subgroup and Frattini subgroup are equal and have order $r$.
The Frattini subgroup is the intersection of the maximal subgroups.
An $r$-group is of symplectic type if every characteristic abelian
subgroup is cyclic.
If $E$ is extraspecial of order $r^{1+2m}$, the commutator induces a
nondegenerate alternating form on the $2m$-dimensional space $E/Z(E)$
over $\F_r$. For $r=2$, squaring also defines a quadratic form.
We write $E=2_+^{1+2m}$ or $2_-^{1+2m}$ according as its maximal
totally singular subspaces have dimension $m$ or $m-1$.

For an extraspecial $2$-group $E_0$, the central product
$C_4\circ E_0$ identifies the involution of the cyclic group $C_4$
with the nonidentity element of $Z(E_0)$. When $C_4$ acts as scalars,
we call this a scalar enlargement. The two extraspecial types give
isomorphic enlargements, denoted by $C_4\circ2^{1+2m}$.
Their centres have order $4$, and their central quotients carry the
nondegenerate alternating form induced by commutation.

\begin{proposition}\label{prop:symplectic-orbits}
Let $V$ be an $\F_Q$-space and let $E\triangleleft G\leq\Gamma L(V)$
with $E\leq\GL(V)$. Suppose that $E$ is an $r$-group for a prime
$r$ different from the characteristic of $\F_Q$.
Suppose that $V_E\cong U^{\oplus k}$, where $U$ is faithful and
absolutely irreducible. Assume that $E$ belongs to one of the
following families; in the first row it is extraspecial of order
$r^{1+2m}$ and exponent $r$.
Write $d_0=\dim_{\F_Q}U$ and $t=Q^k$.
Then $E\leq A(G)$ and $|G:A(G)|$ divides $M_E(t)$, where
\[
\begin{array}{c|c|c|c}
E&\text{range}&d_0&M_E(t)\\ \hline
r^{1+2m}&r\text{ odd},\ m\geq1&r^m&
\displaystyle\frac{t-1}{r}\prod_{i=1}^{m}(r^i+1)\\[6pt]
2_+^{1+2m}&m\geq1&2^m&
\displaystyle(t-1)\prod_{i=1}^{m-1}(2^i+1)\\[6pt]
2_-^{1+2m}&m\geq2&2^m&
\displaystyle\frac{t^2-1}{8}\prod_{i=2}^{m}(2^i+1)\\[6pt]
C_4\circ2^{1+2m}&m\geq1&2^m&
\displaystyle\frac{t-1}{4}\prod_{i=1}^{m}(2^i+1).
\end{array}
\]
In particular,
\[
 |G:A(G)|\leq M_E(t)\leq t^{d_0/2}-1
 =Q^{\dim_{\F_Q}V/2}-1.
\]
\end{proposition}

\begin{proof}
Let $Z=Z(E)$. We first determine the irreducible degree and prove
that $E\leq A(G)$. We then count the
vectors with largest $E$-stabilizer.

The centre acts faithfully by scalars on $U$, so $r\mid Q-1$;
for a scalar enlargement, $4\mid Q-1$. We claim that the degree in
the table is $d_0=r^m$.
Over an algebraic closure, let $B$ be the preimage in $E$ of a
maximal isotropic subspace of $E/Z$. This is an abelian normal
subgroup. A character of $B$ occurring in $U$ has stabilizer $B$
in $E$, by nondegeneracy of the commutator form and faithfulness
on $Z$. Its $r^m$ conjugates are therefore distinct.
The $E$-span of a line in one of their eigenspaces has dimension
$r^m$: a transversal to $B$ sends the line into distinct
eigenspaces, and $B$ acts on each line by scalars.
Absolute irreducibility gives $d_0=r^m$.

We next show that $E\leq A(G)$. For odd $r$, every noncentral
element $x\in E$ is conjugate to $zx$, where $z$ generates $Z$. Thus its spectrum is invariant under
multiplication by a primitive $r$th root of unity. Since $x^r=1$,
every $r$th root occurs, including $1$. These noncentral elements
generate $E$, so $E\leq A(G)$.

For an ordinary extraspecial $2$-group, every noncentral involution
is conjugate to its negative and hence has eigenvalue $1$.
The quadratic space $E/Z$ has a hyperbolic plane in every case in
the table. Choose singular basis vectors $u,v$ for this plane.
Every nonsingular vector $w$ in its orthogonal complement is
$(w+u+v)+u+v$, a sum of singular vectors. Thus singular vectors
span $E/Z$. Their involutory lifts also generate $Z$, by taking
the commutator of lifts of $u,v$, and consequently generate $E$.
Hence $E\leq A(G)$, including the plus-type case $m=1$.

For a scalar enlargement, write $Z=\langle z\rangle$ with $|z|=4$.
Every nonidentity coset in $E/Z$ contains two involutions, each
conjugate to its negative and hence fixing a nonzero vector.
Their images generate $E/Z$. If $x,y$ are noncommuting such
involutions, then $zxy$ is also an involution. Therefore they
generate $z$ as well, and again $E\leq A(G)$.

We now count vectors with the largest possible $E$-stabilizer.
Let $K\leq E$ be elementary abelian of order $r^j$ with $K\cap Z=1$,
and let $Z_r$ denote the subgroup of order $r$ in $Z$.
The commutator form gives a surjection
\[
 E\longrightarrow\operatorname{Hom}(K,Z_r).
\]
Since $\F_Q$ contains the $r$th roots of unity, the restriction
$U_K$ is a sum of linear-character eigenspaces.
Conjugation by $E$ permutes these eigenspaces by multiplying their
characters by the commutator characters. All characters of $K$
therefore occur with equal multiplicity. Hence
\[
 \dim C_U(K)=r^{m-j},\qquad
 \dim C_V(K)=kr^{m-j}.
\]

For $v\in V^\#$, the stabilizer $E_v$ intersects $Z$ trivially.
Its commutators lie in $Z$, so it is abelian. In the $2$-group cases,
the square of every element lies in $Z$, and hence every element
of $E_v$ has square $1$. Thus $E_v$ is elementary abelian in
all four cases. Its image in $E/Z$ is isotropic, and is totally
singular for an ordinary extraspecial $2$-group.
Consequently $|E_v|\leq r^w$, where $w=m$ except in minus type,
where $w=m-1$.

Let $\mathcal K$ be the set of elementary abelian subgroups of $E$
of order $r^w$ disjoint from $Z$. Each nonzero vector fixed by
$K\in\mathcal K$ has stabilizer exactly $K$.
The sets $C_V(K)\setminus\{0\}$ are therefore pairwise disjoint,
and their union is
\[
 \Omega=\{v\in V^\#:|E_v|=r^w\}.
\]
Because $E\triangleleft G$, the set $\Omega$ is $G$-invariant.

It remains to count the subgroups in $\mathcal K$. Their images in
$E/Z$ are the corresponding maximal isotropic or totally singular
subspaces. Let $\nu_m$ be the number of maximal isotropic subspaces
of a symplectic $2m$-space over $\F_r$.
Counting pairs consisting of such a subspace and a line in it gives
\[
 \nu_m=(r^m+1)\nu_{m-1},\qquad \nu_0=1,
\]
because every line is isotropic and its perpendicular quotient
has dimension $2m-2$. Thus
\[
 \nu_m=\prod_{i=1}^{m}(r^i+1).
\]

For the quadratic spaces over $\F_2$, identify the signs with
$\varepsilon=+1,-1$, and let $z_m^\varepsilon$ count
the singular vectors, including $0$. Splitting off a hyperbolic
plane gives
\[
 z_m^\varepsilon=2z_{m-1}^\varepsilon+2^{2m-2},\qquad
 z_1^+=3,\quad z_1^-=1.
\]
Hence the number of nonzero singular vectors is
$2^{2m-1}+\varepsilon2^{m-1}-1$.
Let $\nu_m^+$ and $\nu_m^-$ count the maximal totally singular
subspaces. Counting a nonzero singular vector in such a subspace,
and then passing to its perpendicular quotient, gives
\[
 \nu_m^+=(2^{m-1}+1)\nu_{m-1}^+,\qquad
 \nu_m^-=(2^m+1)\nu_{m-1}^-.
\]
The initial values are $\nu_1^+=2$ and $\nu_1^-=1$, so
\[
 \nu_m^+=2\prod_{i=1}^{m-1}(2^i+1),\qquad
 \nu_m^-=\prod_{i=2}^{m}(2^i+1).
\]

The preimage of a maximal subspace has $r^w$ complements to $Z$.
For an extraspecial group, this follows because the preimage is
elementary abelian of order $r^{w+1}$. For a scalar enlargement,
the preimage is $C_4\times C_2^m$ and has $2^m$ complements to
$Z(E)\cong C_4$. These complements are exactly the members of
$\mathcal K$ lying above that subspace.
If $\nu$ denotes the appropriate subspace count, then
$|\mathcal K|=r^w\nu$. Every $E$-orbit on $\Omega$ has length
$|E|/r^w$, and each fixed space contributes
$t^{r^{m-w}}-1$ nonzero vectors. Therefore
\[
 |E\backslash\Omega|
 =\frac{r^{2w}\nu}{|E|}\bigl(t^{r^{m-w}}-1\bigr).
\]
This gives the four values of $M_E(t)$ displayed in the table.
Since $E\leq A(G)$, Lemma~\ref{lem:orbit} gives
$|G:A(G)|\mid M_E(t)$.

We finish by proving $M_E(t)\leq t^{d_0/2}-1$.
For odd $r$, the coefficient of $t-1$ is
$r^{-1}\prod_{i=1}^{m}(r^i+1)$, and $t\geq r+1$.
At $m=1$,
\[
 \frac{r+1}{r}\leq\frac43<2
 \leq\frac{t^{r/2}-1}{t-1}.
\]
When $m$ increases by one, this coefficient is multiplied by
$r^{m+1}+1$, whereas
\[
 \frac{t^{r^{m+1}/2}-1}{t^{r^m/2}-1}
 =\sum_{j=0}^{r-1}t^{jr^m/2}
 \geq1+t^{(r-1)r^m/2}
 \geq1+r^{m+1}.
\]
Here $(r-1)r^m/2\geq m+1$. Induction proves the odd-prime case.

For plus type, the initial case $m=1$ is equality. The coefficient
of $t-1$ is multiplied by $2^m+1$ at the next step, while
\[
 \frac{t^{2^m}-1}{t^{2^{m-1}}-1}
 =t^{2^{m-1}}+1\geq2^m+1\qquad(t\geq3).
\]
For scalar enlargements, the initial coefficient is $3/4$ at
$m=1$; the subsequent multiplier is $2^{m+1}+1$, which is at most
$t^{2^{m-1}}+1$ because $t\geq5$.
For minus type, the initial coefficient of $t^2-1$ is $5/8$ at
$m=2$. Its subsequent multiplier is again $2^{m+1}+1$, at most
$t^{2^{m-1}}+1$ for $t\geq3$ and $m\geq2$.
For the last three families, the displayed inequalities follow by
successive squaring from $3\geq2$, $5\geq4$, and $3^2\geq8$,
respectively. This completes the induction.
\end{proof}

The proposition applies to a single normal factor even when other
tensor factors occur: their dimensions are included in the
multiplicity $k$. Thus only the ordinary quaternion factor $Q_8$
requires further consideration among symplectic-type factors.
\section{Tensor products and completion of the proof}

We first describe the normal factors in a primitive linear group and
apply the orbit bounds. We then combine the estimates for the
remaining tensor factors.

\subsection*{The primitive structure}

Let $V=\F_q^d$, and let $G\leq\GL_d(q)$ be irreducible, linearly
primitive and nonsemiregular on $V^\#$. As in
Section~\ref{sec:degree-two}, choose a maximal extension field
$\F_Q$, where $Q=q^e$, such that $G\leq\Gamma L_s(Q)$ and $s=d/e$.
Write
\[
 H=G\cap\GL_s(Q),\qquad L=F^*(H),
\]
and let $p$ be the characteristic of $\F_Q$.
By Lemma~\ref{lem:linear-kernel-absolute}, $H$ acts absolutely
irreducibly. In particular, $O_p(H)=1$: the nonzero fixed space
of this normal $p$-subgroup is $H$-invariant, so it is all of $V$.
Moreover, every abelian characteristic subgroup of $H$ consists of
scalar matrices by Lemma~\ref{lem:characteristic-homogeneity}.

We first describe the nonabelian subgroups $P=O_r(H)$.
Every abelian characteristic subgroup of $P$ is characteristic in
$H$, and hence is scalar and cyclic. Hall's theorem
\cite[pp.~79--80]{Gorenstein} therefore expresses $P$ as a central
product of an extraspecial group and either a cyclic group or,
when $r=2$, a dihedral, generalized quaternion or semidihedral group.
A factor of the latter kind of order at least $16$ is impossible:
its derived subgroup is also $P'$, and is cyclic and noncentral.
This contradicts the fact that the abelian characteristic subgroup
$P'$ of $H$ must be scalar. Factors of order $8$ can be included in
the extraspecial factor. Consequently
\[
 P=C\circ E,\qquad C=Z(P)\leq Z(H),
\]
where $C$ is cyclic and $E$ is extraspecial. For odd $r$, $E$ may
be taken to have exponent $r$ by \cite[p.~80]{Gorenstein}.

For an $r$-group $P$ and $j\geq1$, let $\Omega_j(P)$ be the
subgroup generated by the elements whose orders divide $r^j$.
For odd $r$, the preceding description gives
$\Omega_1(P)=E$. If $r=2$ and $|C|=2$, then $P=E$.
If $r=2$ and $|C|\geq4$, then
\[
 \Omega_2(P)=\Omega_2(C)\circ E\cong C_4\circ E.
\]
Indeed, for $c\in C$ and $u\in E$, we have $(cu)^4=c^4$.
Thus the elements of order dividing $4$ are precisely those in
$\Omega_2(C)E$. In each case the subgroup just chosen is
characteristic in $P$, hence in $H$, and is therefore normal in $G$.
Denote it by $R_r$. In particular, when $|E|=8$ and $|C|\geq4$,
we retain the entire scalar enlargement $C_4\circ E$.

Let $R$ be the product of the subgroups $R_r$ and all components
of $H$. The remaining factors of $F(H)$ are scalar, so
\begin{equation}\label{eq:structure}
 L=Z(H)R.
\end{equation}
The factors $R_r$ commute with one another and with every component,
and distinct components commute. Thus $R$ is a central product,
with at most one symplectic-type factor for each prime.
The group $G$ permutes the components of $H$. Whenever we apply
Lemma~\ref{lem:mixed-full-images}, each subgroup formed from
components is the product of all components in a complete $G$-orbit;
these products, as well as the subgroups $R_r$, are normal in $G$.

By Lemma~\ref{lem:characteristic-homogeneity},
\[
 V_L\cong W^{\oplus k},\qquad
 h=\dim_{\F_Q}W,\qquad s=hk,
\]
where $W$ is faithful and absolutely irreducible.
Since $L=Z(H)R$ and $Z(H)$ acts by scalars, $W$ remains absolutely
irreducible on $R$. Let $R_i$ be one of the noncentral factors of $R$.
It is normal in $R$, so $W_{R_i}$ is semisimple by Clifford's theorem.
Each of the other factors commutes with $R_i$ and therefore preserves
the isotypic components of $W_{R_i}$ (the sums of all constituents
of a given isomorphism type). These components are $R$-invariant,
so $W_{R_i}$ is homogeneous. Write
\[
 \End_{\F_QR_i}(W)\cong M_{u_i}(K_i),
\]
where $u_i$ is the multiplicity and $K_i$ is a finite field.
The centre $K_i$ commutes with $R_i$ and with the other factors,
whose actions lie in this endomorphism algebra. Hence
$K_i\leq\End_{\F_QR}(W)=\F_Q$ and $K_i=\F_Q$.
The constituent of $W_{R_i}$ is thus absolutely irreducible and
faithful. If $U_i$ is such a constituent, then
$W\cong U_i\otimes_{\F_Q}\F_Q^{u_i}$ as an $R_i$-module, and the
other factors act on the multiplicity space. Repeating this
argument gives the tensor decomposition of $W$ over $\F_Q$ into
faithful absolutely irreducible modules for the noncentral factors.

The degree of a factor is the dimension of its irreducible
constituent, and the tensor degree of a product of factors is the
product of their degrees. An element fixing a nonzero vector on a
tensor factor, or a product of factors, fixes a nonzero vector of
$V$ when it acts trivially on the other factors.

The generalized Fitting subgroup is self-centralizing in $H$.
Its centre is an abelian characteristic subgroup of $H$, and hence
$Z(L)=Z(H)$ is scalar. Therefore, with $C=C_G(R)$,
\[
 C\cap\GL_s(Q)=C_H(R)=C_H(L)=Z(H)\leq\F_Q^\times I.
\]
This is the centralizer hypothesis of
Lemma~\ref{lem:mixed-full-images}.

For a component $S$, let $\theta:S\to\GL_m(Q)$ afford its
irreducible constituent. If $g\in N_G(S)$ has field part $\sigma$
and induces $\alpha\in\Aut(S)$, homogeneity implies that
$\theta\circ\alpha$ is equivalent to $\theta^\sigma$.
Hence, for some $T\in\GL_m(Q)$,
\[
 \theta(\alpha(x))=T\theta(x)^\sigma T^{-1}\qquad(x\in S).
\]
Thus $T\sigma$ normalizes $\theta(S)$ and realizes $\alpha$.
The local outer image is consequently bounded by the semilinear
normalizer considered in Proposition~\ref{prop:full-quasisimple},
once the hypotheses of that proposition have been established.

We now apply the orbit bounds before estimating any outer automorphism
groups. If $H$ is semiregular on $V^\#$, then
Lemma~\ref{lem:semiregular-linear-kernel} proves the theorem.
We may therefore assume that $H$ is nonsemiregular, so $s\geq2$.
Also $R\neq1$: otherwise \eqref{eq:structure} and the
self-centralizing property of $L$ would give $H=Z(H)$, a scalar
group.

If a symplectic-type factor other than an ordinary quaternion group
occurs, Proposition~\ref{prop:symplectic-orbits} gives
$|G:A(G)|\leq Q^{s/2}-1$, with all other tensor factors included
in the homogeneous multiplicity. Thus at most one symplectic-type
factor remains, and it is isomorphic to $Q_8$.

For a $G$-orbit of quasisimple components, let $R_0$ be their
product. This is a nontrivial normal subgroup of $G$, so
$C_V(R_0)=0$ by irreducibility and faithfulness.
Corollary~\ref{cor:quasisimple-sylow} proves the theorem if $Q$ has
characteristic $2$, if the simple quotient is of Lie type in the
characteristic of $\F_Q$, or if that quotient is $A_5$ in
characteristic $3$. If there are no components, the remaining
quaternion subgroup also forces $Q$ to be odd.

Throughout the remaining estimates, these cases have been excluded.
In particular, $Q$ is odd and every Lie-type quotient is in
nondefining characteristic. The degree-two lists
\cite[Theorem~1 and Table~2(b)]{HM} and \cite[Table~2]{HMcorr}
then leave only $\SL_2(5)$, in characteristic different from
$2,3,5$. Its faithful degree-two representation is fixed-point-free:
each element is semisimple with determinant $1$, so an element with
eigenvalue $1$ is the identity. Every component of degree at least
$3$ lies in $A(G)$ by Lemma~\ref{lem:qsimple-absorb}, and
Proposition~\ref{prop:full-quasisimple} now applies to its
semilinear normalizer.

\subsection*{Outer automorphisms of component orbits}

\begin{lemma}\label{lem:tensor-numerical}
For integers $a,b\geq2$ and $\ell\geq2$, one has
\[
 \rho_Q(a)\rho_Q(b)\leq\rho_Q(ab),\qquad
 \ell!\rho_Q(a)^\ell\leq\rho_Q(a^\ell).
\]
If $Q\geq9$, then $2^\ell\ell!\leq\rho_Q(2^\ell)$.
\end{lemma}
\begin{proof}
Let $x=\sqrt Q$. Since $ab\geq a+b$ and $x^2-1\geq1$,
\[
 (x^a-1)(x^b-1)\leq x^{a+b}-1
 \leq(x^2-1)(x^{ab}-1).
\]
This proves the first assertion. For the second, if $a\geq3$,
the case $\ell=2$ follows from
$u^3-1\geq2(u-1)^2$ for $u\geq1$, with $u=x^a$.
The induction step follows from
\[
 \frac{\rho_Q(a^{\ell+1})}{\rho_Q(a^\ell)}
 =\sum_{j=0}^{a-1}Q^{ja^\ell/2}
 \geq(\ell+1)\rho_Q(a),
\]
because $a^\ell-a\geq2\ell$, $\rho_Q(a)\leq Q^{a/2}$,
and $2^\ell\geq\ell+1$.
For $a=2$, begin with $2\leq Q+1$ and use
$Q^{2^{\ell-1}}+1\geq\ell+1$.
The last assertion follows in the same way, starting with
$8\leq Q+1$ and using $Q^{2^{\ell-1}}+1\geq2(\ell+1)$.
\end{proof}

Let $R_0$ be the product of a $G$-orbit of
$\ell$ quasisimple components, each of degree $m\geq3$.
The image of $G$ in $\Out(R_0)$ has order at most
\[
 b^\ell\ell!\leq\rho_Q(m^\ell),
\]
where $b\leq\rho_Q(m)$ is the order of the local semilinear outer
image from Proposition~\ref{prop:full-quasisimple}.
Indeed, the permutation image on the components has order at most
$\ell!$. Its kernel, modulo inner automorphisms of $R_0$, embeds
in the product of the local outer images. An automorphism that is
inner on every component is inner on their central product, by
multiplying elements inducing the local inner automorphisms.
The numerical bound follows from Lemma~\ref{lem:tensor-numerical};
for $\ell=1$ it is Proposition~\ref{prop:full-quasisimple} itself.

In what follows, the outer-image order of a component orbit means
the order of this image in $\Out(R_0)$, including the permutation
action on its components.

\subsection*{Tensor products involving degree-two factors}

In the following arguments, the groups act on distinct factors of
a tensor product over $\F_Q$. Eigenvalues may be taken over an
algebraic closure: an $\F_Q$-matrix with eigenvalue $1$ has a
nonzero fixed vector over $\F_Q$ itself. Repeating the tensor module
does not affect these arguments.

\begin{lemma}\label{lem:spectral}
Suppose that commuting subgroups $S,T\leq G$ act on distinct tensor
factors. If $x_1,x_2\in S$ have a common eigenvalue $\lambda$ and
$y\in T$ has eigenvalue $\lambda^{-1}$, then
$x_1x_2^{-1}\in A(G)$. If $S$ is quasisimple and this element is
noncentral in $S$, then $S\leq A(G)$.
\end{lemma}
\begin{proof}
Both $x_1y$ and $x_2y$ have eigenvalue $1$, and their quotient is
$x_1x_2^{-1}$. A noncentral element normally generates a quasisimple
group.
\end{proof}

\begin{lemma}\label{lem:binary-field}
A faithful fixed-point-free degree-two representation of
$\SL_2(5)$ has characteristic different from $2,3,5$, and its
field of definition $\F_Q$ contains a square root of $5$.
In particular, $Q\geq11$.
\end{lemma}
\begin{proof}
The characteristic restriction follows from Lemma~\ref{lem:p}.
Perfectness makes the determinant trivial. An element of order $5$
has eigenvalues $\zeta,\zeta^{-1}$ for a primitive fifth root
of unity $\zeta$. Its trace $t=\zeta+\zeta^{-1}\in\F_Q$ satisfies
$t^2+t-1=0$, so $(2t+1)^2=5$. Thus $Q=7$ is excluded, and
$Q\geq11$.
\end{proof}

There is at most one quaternion factor. Apart from an isolated
degree-two factor, which will be treated in the completion of the
proof, there are three possibilities: at least two degree-two
components and no quaternion factor; a quaternion factor together
with one or more degree-two components; or exactly one degree-two
factor and at least one component of larger degree.

First suppose that there is no quaternion factor and that there
are $t\geq2$ components isomorphic to $\SL_2(5)$, each
fixed-point-free on its degree-two module.
Apply Lemma~\ref{lem:spectral} to elements of order $3$ in two
distinct components. Two conjugates with distinct images modulo
the centre have the same spectrum and a noncentral quotient.
Hence every such component lies in $A(G)$.
Their combined outer image, including all permutations, has order
at most
\[
 2^t t!\leq\rho_Q(2^t),
\]
by Lemmas~\ref{lem:binary-field} and \ref{lem:tensor-numerical}.

Next suppose that a quaternion factor $P\cong Q_8$ occurs together
with a degree-two $\SL_2(5)$ component. Their order-four elements have
reciprocal eigenvalues. Let $i,j$ generate $P$, let $u=ij$, and
choose an element $y$ of order $4$ in the component.
Each of $iy,jy,uy$ has a nonzero fixed vector. The quotients
$ij^{-1}$ and $iu^{-1}$ generate $P$, so $P\leq A(G)$.
Lemma~\ref{lem:spectral}, now using two conjugate order-four
elements of the component, shows that it too lies in $A(G)$.
Their common scalar involution belongs to $A(G)$.
In Lemma~\ref{lem:mixed-full-images}, choose $Z_0$ to contain this
involution. If there is one such component, the resulting factor
apart from $Q-1$ is at most
\[
 \frac{6\cdot2}{2}=6\leq\rho_Q(4).
\]
If there are $t\geq2$ such components, the corresponding
contribution is at most
\[
 3\cdot2^t t!\leq3\rho_Q(2^t)\leq\rho_Q(2^{t+1}),
\]
since $\rho_Q(2f)/\rho_Q(f)=Q^{f/2}+1\geq3$.
The division by the scalar involution is used only once.

The last configuration has exactly one degree-two factor and at least
one component of larger degree. We first combine the degree-two
factor with one component orbit. Any further component orbits are
then absorbed by Lemma~\ref{lem:tensor-numerical}.

Suppose first that the degree-two factor is $P\cong Q_8$.
For a component orbit of tensor degree $f\geq4$ with outer-image
order at most $\rho_Q(f)$,
\[
 24\rho_Q(f)\leq\rho_Q(2f)\qquad(Q\geq5),
\]
because $Q^{f/2}+1\geq26$. At $Q=3$, removing the
characteristic-$3$ part of the divisor replaces $24$ by $8$, and
$8\rho_3(f)\leq\rho_3(2f)$.

For a singleton component $T$ of degree $3$, the remaining list
in Proposition~\ref{prop:full-quasisimple} consists of
$A_5$, $\PSL_2(7)$, $3.A_6$ and $3.A_7$.
These groups have even order and odd centre, so $T$ contains a
noncentral involution $y$. Perfectness makes its determinant
trivial, and its spectrum is $1,-1,-1$.
The central involution $z\in P$ acts as $-I$, so $zy$ fixes a
nonzero vector. Since $T\leq A(G)$, also $z\in A(G)$.
If the outer-image order of $T$ is $b$, its contribution together
with $P$ is therefore at most $12b$.
For $Q\geq5$,
\[
 12b\leq12\rho_Q(3)\leq\rho_Q(6),
\]
since $Q^{3/2}+1>12$.
At $Q=3$, the degree-three bound $b\leq2$ and removal of the
$3$-part give a contribution at most $8<\rho_3(6)=13$.

Suppose instead that the only degree-two factor is
$S\cong\SL_2(5)$.
Here $Q\geq11$ and $|\Aut(S)|=120$. For a component orbit of
tensor degree $f\geq4$,
\[
 120\rho_Q(f)\leq\rho_Q(2f),
\]
because $Q^{f/2}+1\geq122$.
If the additional component $T$ has degree $3$, let $y\in T$
be the involution described above and let $z$ be the central
involution of $S$. Since $z$ acts as $-I$, both $zy$ and $y$
belong to $A(G)$, and hence $z\in A(G)$.
Write $c=|Z(T)|$. The scalar subgroup generated by $Z(T)$ and
$-I$ has order $2c$ and is contained in $A(G)$.
Thus the two factors contribute at most
\[
 \frac{120b}{2c}=\frac{60b}{c}\leq120
 <133\leq Q^2+Q+1=\rho_Q(6).
\]
Here $b\leq2$ if $c=1$, whereas $b\leq4$ if $c=3$, by
Proposition~\ref{prop:full-quasisimple}.

\subsection*{Completion of the proof}

\begin{proof}[Proof of Theorem~\ref{thm:linear}]
Proposition~\ref{prop:imprimitive} reduces the proof to a linearly
primitive group. Use the notation $Q,s,H,L,R,W,h,k$ introduced
above, and write $A=A(G)$. The preceding structural and orbit
arguments leave only the component configurations considered in
this section.

If $R$ has just one noncentral factor and that factor has degree
$2$, Proposition~\ref{prop:isolated-multiplicity-one} gives $s=2$.
Lemmas~\ref{lem:sl25-isolated-exact} and
\ref{lem:q8-isolated-exact} then prove the result.

Suppose that no degree-two factor occurs. Each component orbit has
an outer-image order at most $\rho_Q(f)$, where $f$ is its tensor
degree. Lemma~\ref{lem:tensor-numerical} combines these bounds into
$\rho_Q(h)$. If degree-two factors occur, the estimates above first
combine them with one another, or with one component orbit of
larger degree. They give the same $\rho_Q$ bound for the combined
tensor degree. Applying Lemma~\ref{lem:tensor-numerical} to the
remaining component orbits again gives $\rho_Q(h)$.

Finally, let $C=C_G(R)$. Its linear part is
$C\cap\GL_s(Q)=C_H(R)\leq\F_Q^\times I$.
In Lemma~\ref{lem:mixed-full-images}, choose $Z_0$ as in the relevant
degree-two estimate, or take $Z_0=1$ if no scalar divisor was used.
The bounds above show that the product of the automorphism-image
orders, divided by the single scalar factor $z=|Z_0|$ and with the
characteristic part removed when necessary, is at most $\rho_Q(h)$.
Thus Lemma~\ref{lem:mixed-full-images} yields
\[
 |G:A|\leq(Q-1)\rho_Q(h)
 =Q^{h/2}-1\leq Q^{s/2}-1=q^{d/2}-1.\qedhere
\]
\end{proof}

\begin{proof}[Proof of Theorem~\ref{thm:derangements}]
The imprimitive and primitive nonaffine cases are
\cite[Theorems~1.4 and~1.5]{BCGR}.
In the remaining case, write $G=V\rtimes H$ with $H$ irreducible.
If $H=1$, the group is regular and $|G:D(G)|=1\leq\sqrt n-1$,
since $n\geq4$.
Otherwise the exclusion of primitive Frobenius groups says that
$H$ is nonsemiregular on $V^\#$.
Equation~\eqref{eq:affine} and Theorem~\ref{thm:linear} give
\[
 |G:D(G)|=|H:A(H)|\leq |V|^{1/2}-1=\sqrt n-1.\qedhere
\]
\end{proof}

\section*{Acknowledgement}
The first author was supported by the National Natural Science Foundation of China (Grant No.~12501023) and the China Postdoctoral Science Foundation (No.~2026T190817). The second author was supported in part by Simons Foundation Award No.~918096. 
OpenAI's ChatGPT was used for mathematical exploration and editorial
assistance. The authors have checked the final arguments and are responsible
for the contents of the paper.


\begin{thebibliography}{99}

\bibitem{BCGR}
R.~A. Bailey, P.~J. Cameron, M. Giudici and G.~F. Royle,
Groups generated by derangements,
\emph{J. Algebra} \textbf{572} (2021), 245--262.

\bibitem{BG}
T.~C. Burness and R.~M. Guralnick,
On the generation of simple groups by Sylow subgroups,
in \emph{Amitsur Centennial Symposium},
Contemp. Math. \textbf{800},
American Mathematical Society, Providence, RI, 2024, 81--100;
\href{https://arxiv.org/abs/2204.04311v2}{arXiv:2204.04311v2}.

\bibitem{CC}
P.~J. Cameron and A.~M. Cohen,
On the number of fixed point free elements in a permutation group,
\emph{Discrete Math.} \textbf{106/107} (1992), 135--138.

\bibitem{Atlas}
J.~H. Conway, R.~T. Curtis, S.~P. Norton, R.~A. Parker and R.~A. Wilson,
\emph{Atlas of Finite Groups},
Oxford University Press, Oxford, 1985.

\bibitem{GLMS}
M. Garonzi, D. Levy, A. Mar\'oti and I.~I. Simion,
Minimal length factorizations of finite simple groups of Lie type
by unipotent Sylow subgroups,
\emph{J. Group Theory} \textbf{19} (2016), 337--346.

\bibitem{Garzoni}
D. Garzoni,
Derangements in non-Frobenius groups,
\emph{Proc. Lond. Math. Soc.} \textbf{131} (2025), e70091.

\bibitem{Gorenstein}
D. Gorenstein,
On a theorem of Philip Hall,
\emph{Pacific J. Math.} \textbf{19} (1966), 77--80.

\bibitem{GMP}
R.~M. Guralnick, A. Mar\'oti and L. Pyber,
Normalizers of primitive permutation groups,
\emph{Adv. Math.} \textbf{310} (2017), 1017--1063;
\href{https://arxiv.org/abs/1603.00187v2}{arXiv:1603.00187v2}.

\bibitem{HM}
G. Hiss and G. Malle,
Low-dimensional representations of quasi-simple groups,
\emph{LMS J. Comput. Math.} \textbf{4} (2001), 22--63.

\bibitem{HMcorr}
G. Hiss and G. Malle,
Corrigenda: Low-dimensional representations of quasi-simple groups,
\emph{LMS J. Comput. Math.} \textbf{5} (2002), 95--126.

\bibitem{Mazurov}
V. Mazurov,
A new proof of Zassenhaus theorem on finite groups of fixed-point-free automorphisms,
\emph{J. Algebra} \textbf{263} (2003), 1--7.

\bibitem{Zantema}
H. Zantema,
Integer valued polynomials over a number field,
\emph{Manuscripta Math.} \textbf{40} (1982), 155--203.

\end{thebibliography}
\end{document}